\documentclass[11pt]{amsart}
\usepackage{amsmath,amsthm,amssymb,appendix,bm,doi,graphicx,hyperref,mathrsfs,geometry,graphics,lipsum,tikz,fancyhdr,etoolbox,lmodern,fontenc,picinpar,verbatim}
\usepackage[capitalise]{cleveref}
\usepackage[OT2,OT1]{fontenc}
\usepackage[all]{xy}
\usepackage[framemethod=tikz]{mdframed}

\usepackage{indentfirst}

\newtheorem{theorem}{Theorem}[section]
\newtheorem{proposition}[theorem]{Proposition}

\newtheorem{lemma}[theorem]{Lemma}
\theoremstyle{definition}

\theoremstyle{definition}
\newtheorem{definition}[theorem]{Definition}

\usepackage{mathtools,booktabs,array,tabularx,longtable,enumitem,microtype,xcolor}
\usepackage[T1]{fontenc}
\allowdisplaybreaks
\setlist{nosep}
\hypersetup{colorlinks=true,linkcolor=blue!45!black,citecolor=blue!45!black,urlcolor=blue!45!black}

\newcommand{\Q}{\mathbb Q}
\newcommand{\Z}{\mathbb Z}
\newcommand{\Zp}{\mathbb Z_p}

\newcommand{\D}{q\frac{d}{dq}}
\newcommand{\res}{\operatorname{res}}
\newcommand{\eps}{\epsilon}
\newcommand{\Ap}{\mathcal A}

\title[Explicit Supercongruences via Deformations of Ap\'ery Sequences]
{Explicit Rodriguez--Villegas Supercongruences via Deformations of Ap\'ery Sequence}
\author{Yibing Chen}
\address{Beijing International Center for Mathematical Research, Peking University, 100871, China}
\email{\href{mailto:c_yb@pku.edu.cn}{\nolinkurl{c_yb@pku.edu.cn}}}
\begin{document}

\begin{abstract}
We give an alternative explicit proof of four
Rodriguez--Villegas supercongruences relating truncated
hypergeometric series to Fourier coefficients of
weight-four modular forms.
Our approach is based on two deformations of the
classical Ap\'ery sequence: one arising from the
polynomial extension of its hypergeometric representation,
and the other from the inverse modular parametrization
of its generating series.
A factorization of the Ap\'ery differential operator
allows us to show that the two deformations satisfy
the same recurrence modulo $p^3$.
A formal residue calculation then yields the desired
supercongruences, without invoking the arithmetic geometry
of the associated rigid Calabi--Yau threefolds. 
\end{abstract}

\maketitle

\tableofcontents

\section{Introduction}\label{sec:intro}

The supercongruences conjectured by Rodriguez--Villegas
\cite{RV} relate truncated hypergeometric series to
Fourier coefficients of modular forms associated with
rigid Calabi--Yau threefolds. The proofs of Long, Tu, Yui and Zudilin
\cite{LTYZ} rely essentially on the arithmetic geometry and modularity
of these threefolds, together with $p$-adic analysis of
hypergeometric functions. In this paper, we develop a uniform and
elementary approach to deal with the four diagonal cases with hypergeometric parameters
$(1/d,1/d,1-1/d,1-1/d)$, where $d\in\mathcal D:=\{2,3,4,6\}$, without using
any geometry of Calabi--Yau threefolds. 

To be more precise, we will give an alternative proof of the following theorem. 

\begin{theorem}\label{thm:LTYZ}
Let $d\in\mathcal D:=\{2,3,4,6\}$. There exists a normalized cuspidal Hecke
eigenform of weight four
\[
 f_d(\tau)=\sum_{n\geq 1}a_n(f_d)q^n,
 \qquad q=e^{2\pi i\tau},
\]
such that for every prime $p>3$,
\begin{equation}\label{eq:LTYZ-supercongruence}
 H_p(1/d)
 \equiv a_p(f_d)\pmod{p^3}, \qquad
 H_p(a):=\sum_{k=0}^{p-1}
 \frac{(a)_k^2(1-a)_k^2}{(k!)^4},\quad a\in\Q, 
\end{equation}
and here $(a)_k=a(a+1)\cdots(a+k-1)$ denotes the Pochhammer
symbol, with $(a)_0=1$.
\end{theorem}

Our starting point is the observation that these truncated
hypergeometric sums can be interpreted as special values of a
deformation of the classical Ap\'ery sequence.
Motivated by the hypergeometric interpolation of the Ap\'ery
numbers studied by Golyshev and Zagier \cite{GZInterpolated},
we replace the integer index by an indeterminate and introduce
the truncated polynomial
\[
 P_p(X):=\sum_{k=0}^{p-1}
 \frac{(-X)_k^2(X+1)_k^2}{(k!)^4}.
\]
An explicit identity shows that this polynomial satisfies
a deformation of the classical three-term Ap\'ery recurrence
with a computable boundary term.
Under a $p$-adic shift $X=n+\eps$, with $\eps\in p\Zp$,
this boundary term vanishes modulo $p^3$ for $0\le n<p$.

We then construct a second deformation, related to the
Frobenius deformation of the Ap\'ery recurrence studied by
Golyshev and Zagier \cite{GZGamma}.
Writing $Q(y):=yU(y)$ for the compositional inverse of the
modular parameter $y(q)$, we consider
\[
 W_E(y):=\Ap(y)U(y)^E\in\Q[E][[y]].
\]
Since $U(y)\in1+y\Z[[y]]$, this is well defined. 
A factorization of the Ap\'ery differential operator implies
that the corresponding differential equation has an error
term divisible by $E^3$.
Specializing to $E=\eps\in p\Zp$, we show that the two
deformations satisfy the same recurrence modulo $p^3$. 
Comparing their initial conditions yields
\[
 P_p(n+\epsilon)\equiv
 [y^n]W_\epsilon(y)
 \pmod{p^3}.
\]

Finally, a formal residue calculation identifies the deformed
Ap\'ery coefficients exactly with the prime-indexed Fourier
coefficients of four weight-four newforms. Specializing
$\epsilon=-p/d$ establishes the desired supercongruences.
This approach explains the modulus $p^3$ directly through the
algebraic and differential structures of the Ap\'ery sequence.

\textbf{Acknowledgments:}
The author is grateful to BICMR for its financial support and for providing a free and stimulating research environment.

\textbf{AI statement:}
AI tools were used to assist with writing, proving identities, checking computational results, and reviewing technical details for consistency and accuracy. The author independently reviewed the AI--assisted work and take full responsibility for the content and correctness of the paper.

\section{Ap\'ery numbers and modular parametrization}\label{sec:framework}

In this section, we collect some basic facts about the classical
Ap\'ery sequence and recall several standard results on modular forms.
Using the modular parametrization of the Ap\'ery generating series
due to Chan and Zudilin, we establish a family of differential
identities relating this generating series to the four weight-four
newforms appearing in \cref{thm:LTYZ}. 

\subsection{Ap\'ery numbers and Ap\'ery polynomials}

We will start from the following definitions, and prove some easy properties of them. 

\begin{definition}\label{def:sequences}
The Ap\'ery numbers and their generating series are
\begin{equation}\label{eq:gamma-def}
 \alpha_n:=\sum_{k=0}^n\binom nk^2\binom{n+k}{k}^2,\qquad
 \Ap(z):=\sum_{n\ge0}\alpha_nz^n.
\end{equation}
\end{definition}

\begin{definition}\label{def:truncated-apery}
For a prime $p$, define the truncated Ap\'ery polynomial
\begin{equation}\label{eq:Pp}
 P_p(X):=\sum_{k=0}^{p-1}B(X,k),\qquad
 B(X,k):=\frac{(-X)_k^2(X+1)_k^2}{(k!)^4}.
\end{equation}
Since $k!$ is a $p$-adic unit for $k<p$, one has $P_p(X)\in\Zp[X]$.
\end{definition}

\begin{lemma}\label{lem:apery-hypergeom}
For every $n\ge0$,
\[
 \alpha_n={}_4F_3\!\left(\begin{matrix}-n,-n,n+1,n+1\\1,1,1\end{matrix};1\right)
 =\sum_{k=0}^{n}\frac{(-n)_k^2(n+1)_k^2}{(k!)^4}.
\]
\end{lemma}

\begin{proof}
For $0\le k\le n$, the identities $(-n)_k=(-1)^k n!/(n-k)!$ and
$(n+1)_k=(n+k)!/n!$ give
$(-n)_k^2(n+1)_k^2/(k!)^4=\binom{n}{k}^2\binom{n+k}{k}^2$.
The series terminates at $k=n$.
\end{proof}

For $d\in\mathcal D$, let $j_d$ be the least positive residue of $p$ modulo $d$ and put $n_d=(p-j_d)/d$. 

\begin{proposition}\label{prop:Hp-apery}
For prime $p$, one has 
\begin{enumerate}
    \item $P_p(-1-X)=P_p(X)$, 
    \item $P_p(-a)=H_p(a)$ for $a\in\Q$, 
    \item $P_p(n)=\alpha_n$ for integers $0\le n<p$, 
    \item for $d\in\mathcal D$ and $p>3$, $H_p(1/d)=P_p(n_d-p/d)\in\Q\cap\Z_p$.
\end{enumerate}
\end{proposition}

\begin{proof}
For the first identity, note that the reflection $X\mapsto-1-X$ exchanges the two Pochhammer symbols in $B(X,k)$. 
The second identity follows from the definition of $H_p$. 
The third identity is from \cref{lem:apery-hypergeom}, since $B(n,k)=0$ for $k>n$. 
Finally, $n_d-p/d=-j_d/d$, where $j_d=1$ for $d=2$ and $j_d\in\{1,d-1\}$ otherwise. Reflection and the definition of $H_p(1/d)$ gives the last assertion in either case.
\end{proof}

\subsection{Modular parametrization}

Now we turn to the modular parametrization. 
Put $q:=e^{2\pi i\tau}$ and $\eta_m:=\eta(m\tau)$, where
$\eta(\tau):=q^{1/24}\prod_{n\ge1}(1-q^n)$ is the Dedekind eta function. 
For a power series $F(q)$, write $a_n(F)=[q^n]F(q)$. Define the weight--$4$ forms
\[
\footnotesize
\begin{array}{c|c|c|c|c}
d & \text{level } N_d & \text{LMFDB label}
  & \text{eta expression} & \text{Fourier expansion} \\ \hline 
2 & 8 & \texttt{8.4.a.a}
  & f_2=\eta_2^4\eta_4^4
  & q - 4q^3 - 2q^5 + 24q^7 - 11q^9 + O(q^{11})
  \\[6pt]
3 & 27 & \texttt{27.4.a.a}
  & f_3=\eta_1^3\eta_3^4\eta_9
    -27\eta_3\eta_9^4\eta_{27}^3
  & q - 3q^2 + q^4 - 15q^5 - 25q^7 + O(q^8)
    \\[6pt]
4 & 32 & \texttt{32.4.a.a}
  & f_4=\dfrac{\eta_4^{10}}{\eta_8^2}
    -8\dfrac{\eta_8^{10}}{\eta_4^2}
  & q - 8q^3 - 10q^5 - 16q^7 + 37q^9 + O(q^{11})
    \\[10pt]
6 & 216 & \texttt{216.4.a.c}
  & \begin{aligned}
    f_6&=\dfrac{\eta_{12}^8\eta_{18}^4}{\eta_{36}^4}
    -9\dfrac{\eta_{12}^4\eta_{18}^8}{\eta_6^4}\\
    &+\dfrac{\eta_6^8\eta_{36}^4}{\eta_{18}^4}
    -9\dfrac{\eta_6^4\eta_{36}^8}{\eta_{12}^4}
    \end{aligned}
  & q + q^5 - 9q^7 - 17q^{11} - 44q^{13} + O(q^{17})
\end{array}
\]

Here these eta expressions are only used to determine the Hecke eigenforms in \cref{thm:LTYZ}. 
So these forms are expected to satisfy $H_p(1/d)\equiv a_p(f_d)\pmod{p^3}$. 
However, later, our modular parametrization will produce different eta expressions. 

For any eta quotient, we shall use the following standard criteria. Consider the eta quotient
$F=\prod_{\delta\mid N}\eta(\delta\tau)^{r_\delta}$ of integral weight
$k=\frac12\sum r_\delta$, the Newman--Ligozat criterion gives the transformation law on $\Gamma_0(N)$ when
\begin{equation}\label{eq:eta-congruence}
 \sum_{\delta\mid N}\delta r_\delta\equiv
 \sum_{\delta\mid N}\frac{N}{\delta}r_\delta\equiv0\pmod{24}.
\end{equation}
At a cusp $a/c$, where $c\mid N$ and $(a,c)=1$, its order is
\begin{equation}\label{eq:cusp-order}
 \frac{N}{24\gcd(c,N/c)c}
 \sum_{\delta\mid N}\frac{\gcd(c,\delta)^2r_\delta}{\delta}.
\end{equation}
If all these orders are positive, the eta quotient is cuspidal; if
$(-1)^k\prod\delta^{r_\delta}$ is a rational square, its character is trivial \cite[Theorems~1.64--1.65]{Ono}.  We also use that
$E_2(d\tau)-mE_2(md\tau)$ is a genuine weight-two modular form on $\Gamma_0(md)$.

We will also use Sturm bounds to determine whether two modular forms are equal. 
For two modular forms of the same weight and level, equality follows once their Fourier coefficients agree through the bound
\begin{equation}\label{eq:sturm-bound}
 B_k(N)=\left\lfloor\frac{k}{12}[\mathrm{SL}_2(\Z):\Gamma_0(N)]\right\rfloor,
 \qquad
 [\mathrm{SL}_2(\Z):\Gamma_0(N)]=N\prod_{\ell\mid N}\left(1+\frac1\ell\right),
\end{equation}
where $\ell$ runs over the primes dividing $N$ \cite{Sturm}.

Now we define
\[
 x=\left(\frac{\eta_3\eta_6}{\eta_1\eta_2}\right)^4,\qquad
 y=\left(\frac{\eta_1\eta_6}{\eta_2\eta_3}\right)^{12},\qquad
 Z=\frac{(\eta_1\eta_2)^3}{\eta_3\eta_6}.
\]
By \cite[equations~(2.1)--(2.6)]{CZ}, the functions
$x=q+O(q^2)$ and $y=q+O(q^2)$ are Hauptmoduln for
$\Gamma_0(6)_{+2}$ and $\Gamma_0(6)_{+6}$, respectively,
and $Z=1+O(q)$ belongs to $M_2(\Gamma_0(6))$.
Here $\Gamma_0(N)_{+k}$ denotes the Atkin--Lehner extension
of $\Gamma_0(N)$ obtained by adjoining $w_k$.

\begin{theorem}[Chan--Zudilin]\label{thm:CZ}
Formally in $\Q[[q]]$, 
\[
 \Ap(y)=\frac{(\eta_2\eta_3)^7}{(\eta_1\eta_6)^5}
 =Z\sqrt{\frac{x}{y}},
\]
is a holomorphic modular form for $\Gamma_0(6)$ of weight two, 
where the square root takes the branch with constant term $1$.
\end{theorem}
\begin{proof}
The identity is \cite[Proposition~2.1, equation~(2.7)]{CZ}, with the Ap\'ery generating series as in \cite[(1.1), (1.4)]{CZ}, follows by substituting the eta quotients for $x$, $y$, and $Z$. 
\end{proof}

Write $E_2(\tau):=1-24\sum_{n\ge1}\sigma_1(n)q^n$, where $\sigma_1(n)=\sum_{m\mid n}m$. 

\begin{lemma}\label{lem:dlog}
One has $\D\log y=(1-9x)Z$.
\end{lemma}
\begin{proof}
Using $\D\log\eta=E_2/24$, we obtain
\[
 \D\log y
 =\frac12\bigl(
 E_2(\tau)-2E_2(2\tau)
 -3E_2(3\tau)+6E_2(6\tau)
 \bigr)
 \in M_2(\Gamma_0(6)).
\]
By the eta-quotient criterion, both
$Z=\eta_1^3\eta_2^3/(\eta_3\eta_6)$ and
$xZ=\eta_3^3\eta_6^3/(\eta_1\eta_2)$
belong to $M_2(\Gamma_0(6))$.
Their cusp orders at denominators $c=1,2,3,6$
are $(1,1,0,0)$ and $(0,0,1,1)$, respectively.

Since $[\mathrm{SL}_2(\Z):\Gamma_0(6)]=12$,
the Sturm bound in weight $2$ is $2$.
Using $x=q+4q^2+O(q^3)$ and
$Z=1-3q-3q^2+O(q^3)$, we find
\[
 \D\log y=(1-9x)Z+O(q^3).
\]
The desired identity follows from Sturm's theorem.
\end{proof}

\begin{definition}\label{def:Ks}
For a rational number $r$, let
\[
 K_r:=\Ap(y)y^r\D\log y,
\]
where $y^r$ denotes the local branch determined by $y^r=q^r+O(q^{1+r})$. 
\end{definition}

\begin{proposition}\label{prop:universal-branch}
For every rational $r$,
\begin{align*}
K_r
&=(1-9x)Z^2x^{1/2}y^{r-1/2}\\
&=\eta_1^{12r-2}\eta_2^{10-12r}
  \eta_3^{6-12r}\eta_6^{12r-6}-9\eta_1^{12r-6}\eta_2^{6-12r}
  \eta_3^{10-12r}\eta_6^{12r-2}.
\end{align*}
and
$K_r\,dq/q=\Ap(y)y^r\,dy/y$.
\end{proposition}
\begin{proof}
The first expression follows by multiplying the two identities in \cref{thm:CZ,lem:dlog}. 
The differential identity is simply $\D\log y\,dq/q=dy/y$.
\end{proof}

Define the integral local coordinates
\begin{equation}\label{eq:td-def}
 t_d:=y(q^d)^{1/d}=\left(\frac{\eta_d\eta_{6d}}{\eta_{2d}\eta_{3d}}\right)^{12/d}
 =q+O(q^2),\qquad d\in\mathcal D. 
\end{equation}

For $d\in\mathcal D$, the coordinate of \eqref{eq:td-def} satisfies $t_d^d=y(d\cdot\tau)$.  Its infinite product has integral exponents and leading term $q$, hence $t_d\in q\Z[[q]]$ with leading coefficient $1$. 

The $q$-series expansions are
\begin{align*}
 t_2&=q-6q^3+15q^5-20q^7+15q^9-12q^{11}+37q^{13}+\cdots,\\
 t_3&=q-4q^4+6q^7-4q^{10}+q^{13}-4q^{16}+16q^{19}+\cdots,\\
 t_4&=q-3q^5+3q^9-q^{13}-3q^{21}+9q^{25}-12q^{29}+\cdots,\\
 t_6&=q-2q^7+q^{13}-2q^{31}+4q^{37}-4q^{43}+4q^{49}+\cdots.
\end{align*}

\begin{proposition}\label{prop:scaled-differential}
For $d\in\mathcal D$ and an integer $s\in J_d:=\{1,d-1\}$,
\[
 K_{s/d}(d\cdot\tau)\frac{dq}{q}=\Ap(t_d^d)t_d^s\frac{dt_d}{t_d}.
\]
Thus the single branch for $d=2$ has differential
$\Ap(t_2^2)t_2\,dt_2/t_2$, while the sum of the two distinct branches for $d=3,4,6$ has differential
$\Ap(t_d^d)(t_d+t_d^{d-1})\,dt_d/t_d$.
\end{proposition}
\begin{proof}
Apply \cref{prop:universal-branch} at $d\cdot\tau$.  Since the nome changes from $q$ to $q^d$, both $dq/q$ and $dy/y$ acquire the same factor $d$.  Cancelling this factor and using $y(d\tau)=t_d^d$ gives the formula.  For the final statement sum the distinct branches $1/d$ and $1-1/d$; for $d=2$ they coincide and are taken only once.
\end{proof}

\begin{theorem}[Ap\'ery differentials]\label{thm:diagonal-differentials}
For $d\in\mathcal D$ the following are identities:
\begin{equation}\label{eq:diagonal-differentials}
 \mathcal F_d(q)\frac{dq}{q}=
 \begin{cases}
 \Ap(t_2^2)t_2\,\dfrac{dt_2}{t_2},&d=2,\\[2pt]
 \Ap(t_d^d)(t_d+t_d^{d-1})\,\dfrac{dt_d}{t_d},&d=3,4,6.
 \end{cases}
\end{equation}
here
\begin{equation}\label{eq:Fd-def}
 \mathcal F_2:=f_2-9V_3f_2,\quad
 \mathcal F_3:=f_3+4V_2f_3,\quad
 \mathcal F_4:=f_4+9V_3f_4,\quad
 \mathcal F_6:=f_6,
\end{equation}
where $(V_mF)(\tau):=F(m\tau)$. 
Hence for $p>3$, $a_p(\mathcal F_d)=[q^p]\mathcal F_d=[q^p]f_d=a_p(f_d)$. 
\end{theorem}

\begin{proof}
The eta expressions now come directly from \cref{prop:universal-branch}. 

Put $\mathcal G_2=K_{1/2}(2\tau)$ and $\mathcal G_d=K_{1/d}(d\tau)+K_{1-1/d}(d\tau)$ for $d>2$.  Since
\[
K_{s/d}(d\tau)=\eta_d^{12s/d-2}\eta_{2d}^{10-12s/d}
  \eta_{3d}^{6-12s/d}\eta_{6d}^{12s/d-6}-9\eta_d^{12s/d-6}\eta_{2d}^{6-12s/d}
  \eta_{3d}^{10-12s/d}\eta_{6d}^{12s/d-2}, 
\]
one obtains the following forms.

\paragraph{The case \texorpdfstring{$d=2$}{d=2}}
For $r=1/2$, \cref{prop:universal-branch} gives
$K_{1/2}=\eta_1^4\eta_2^4-9\eta_3^4\eta_6^4$.  Hence
\[
 \mathcal G_2=\eta_2^4\eta_4^4-9\eta_6^4\eta_{12}^4.
\]
Here $f_2 \in S_4(\Gamma_0(8))$, $\mathcal F_2=f_2-9V_3f_2\in S_4(\Gamma_0(24))$ and by eta-quotient criterion $\mathcal G_2\in S_4(\Gamma_0(24))$, all with trivial character.  The details that compares $\mathcal F_2=\mathcal G_2$ are in \cref{app:certificates}.

\paragraph{The case \texorpdfstring{$d=3$}{d=3}}
The branches $r=1/3$ and $2/3$ give
\begin{align*}
 \mathcal G_3={}&
 \frac{\eta_3^2\eta_6^6\eta_9^2}{\eta_{18}^2}
 -9\frac{\eta_6^2\eta_9^6\eta_{18}^2}{\eta_3^2}
 +\frac{\eta_3^6\eta_6^2\eta_{18}^2}{\eta_9^2}
 -9\frac{\eta_3^2\eta_9^2\eta_{18}^6}{\eta_6^2}.
\end{align*}
Here $f_3 \in S_4(\Gamma_0(27))$, $\mathcal F_3=f_3+4V_2f_3\in S_4(\Gamma_0(54))$ and by eta-quotient criterion $\mathcal G_3\in S_4(\Gamma_0(54))$, all with trivial character.  The details that compares $\mathcal F_3=\mathcal G_3$ are in \cref{app:certificates}.

\paragraph{The case \texorpdfstring{$d=4$}{d=4}}
The branches $r=1/4$ and $3/4$ give
\begin{align*}
 \mathcal G_4={}&
 \frac{\eta_4\eta_8^7\eta_{12}^3}{\eta_{24}^3}
 -9\frac{\eta_8^3\eta_{12}^7\eta_{24}}{\eta_4^3}
 +\frac{\eta_4^7\eta_8\eta_{24}^3}{\eta_{12}^3}
 -9\frac{\eta_4^3\eta_{12}\eta_{24}^7}{\eta_8^3}.
\end{align*}
Here $f_4 \in S_4(\Gamma_0(32))$, $\mathcal F_4=f_4+9V_3f_4\in S_4(\Gamma_0(96))$ and by eta-quotient criterion $\mathcal G_4\in S_4(\Gamma_0(96))$, all with trivial character.  The details that compares $\mathcal F_4=\mathcal G_4$ are in \cref{app:certificates}.

\paragraph{The case \texorpdfstring{$d=6$}{d=6}}
For $r=1/6$ and $5/6$ the two scaled branches are
\begin{align*}
 K_{1/6}(6\tau)=
 \frac{\eta_{12}^8\eta_{18}^4}{\eta_{36}^4}
 -9\frac{\eta_{12}^4\eta_{18}^8}{\eta_6^4},\qquad
 K_{5/6}(6\tau)=
 \frac{\eta_6^8\eta_{36}^4}{\eta_{18}^4}
 -9\frac{\eta_6^4\eta_{36}^8}{\eta_{12}^4}.
\end{align*}
Here $f_6 \in S_4(\Gamma_0(216))$, $\mathcal F_6=f_6\in S_4(\Gamma_0(216))$ and by eta-quotient criterion $\mathcal G_6\in S_4(\Gamma_0(216))$, all with trivial character.  The details that compares $\mathcal F_6=\mathcal G_6$ are in \cref{app:certificates}.
\end{proof}

\section{Supercongruences from deformations of Ap\'ery sequence}\label{sec:supercongruences}
\subsection{A finite telescoping identity}
We begin with a finite telescoping identity underlying the
functional equation for the interpolated Ap\'ery numbers
in \cite[Section~2, p.~285]{GZInterpolated}.
For completeness, we give a direct proof in our notation.

\begin{lemma}\label{lem:telescoping}
For $k\ge1$, and an indeterminate $X$, define 
\begin{align*}
R(X)&:=(2X+1)(17X(X+1)+5), \\
C(X,k)&:=-4(2X+1)\bigl(-2k^2+3k+4X(X+1)\bigr),\\
S(X,k)&:=C(X,k)B(X,k-1),
\end{align*}
and set $S(X,0)=B(X,-1)=0$. Then, for every $k\ge0$,
\begin{align}\label{eq:telescoping}
 &(X+1)^3B(X+1,k)-R(X)B(X,k)+X^3B(X-1,k)\notag\\
 &\hspace{35mm}=S(X,k+1)-S(X,k).
\end{align}
Consequently,
\begin{align}\label{eq:finite-recurrence}
 &(X+1)^3P_p(X+1)-R(X)P_p(X)+X^3P_p(X-1)\notag\\
 &\hspace{35mm}=C(X,p)B(X,p-1).
\end{align}
\end{lemma}
\begin{proof}
For $k=0$, \eqref{eq:telescoping} reduces to $(X+1)^3-R(X)+X^3=C(X,1)$. For $k\ge1$, divide by $B(X,k)$ in $\Q(X)$ and use
\[
 \frac{B(X+1,k)}{B(X,k)}=\frac{(X+k+1)^2}{(X-k+1)^2},\quad
 \frac{B(X-1,k)}{B(X,k)}=\frac{(X-k)^2}{(X+k)^2},
\]
 together with $B(X,k-1)/B(X,k)=k^4/((X-k+1)^2(X+k)^2)$. After multiplication by $(X-k+1)^2(X+k)^2$, the required equality is
\begin{align*}
 &(X+1)^3(X+k+1)^2(X+k)^2
 -R(X)(X-k+1)^2(X+k)^2
       +X^3(X-k)^2(X-k+1)^2\\
 =&C(X,k+1)(X-k+1)^2(X+k)^2-k^4C(X,k),
\end{align*}
which follows by expanding both sides. This proves the polynomial identity, including at the zeros of the denominators. Summation over $0\le k<p$ gives \eqref{eq:finite-recurrence}.
\end{proof}

Then we can introduce an error term $\epsilon$ and analyse modulo prime power. 

\begin{lemma}\label{lem:shifted-recurrence}
Let $p>3$ be prime and $\eps\in p\Zp$. Set $u_n=P_p(n+\eps)$ for integers $n\ge-1$. Then $u_0=P_p(\epsilon)\equiv1\pmod{p^3}$, and for $0\le n\le p-1$,
\begin{equation}\label{eq:shifted-recurrence}
 (n+1+\eps)^3u_{n+1}-R(n+\eps)u_n+(n+\eps)^3u_{n-1}
 \equiv0\pmod{p^3}.
\end{equation}
\end{lemma}

\begin{proof}
For $1\le n\le p-2$, the products
$(-(n+\eps))_{p-1}$ and $(n+\eps+1)_{p-1}$
contain the factors $-\eps$ and $p+\eps$, respectively.
Hence $B(n+\eps,p-1)\in p^4\Zp$.

For $n=0$ or $n=p-1$, at least one of these products
lies in $p\Zp$, so that
$B(n+\eps,p-1)\in p^2\Zp$.
Moreover, since $n+\eps\equiv0$ or $-1\pmod p$,
the definition of $C(X,k)$ gives
$C(n+\eps,p)\in p\Zp$.
Thus the right-hand side of \eqref{eq:finite-recurrence}
is divisible by $p^3$ for all $0\le n\le p-1$.

For $1\le k<p$, the congruences
\[
 (-\eps)_k\equiv-\eps(k-1)!\pmod{p^2},
 \qquad
 (1+\eps)_k\equiv k!\pmod p
\]
give $B(\eps,k)\equiv\eps^2/k^2\pmod{p^3}$.
Since $p>3$, we have
$\sum_{k=1}^{p-1}k^{-2}\equiv0\pmod p$.
Consequently,
\[
 P_p(\eps)
 \equiv1+\eps^2\sum_{k=1}^{p-1}\frac{1}{k^2}
 \equiv1\pmod{p^3}.
\]
The lemma is proved. 
\end{proof}

\subsection{The Ap\'ery differential equation}

Write $\theta=y\,d/dy$ and $\Delta(y)=1-34y+y^2$. Summing \eqref{eq:telescoping} at $X=n$ over $0\le k\le n+1$ gives
$(n+1)^3\alpha_{n+1}-R(n)\alpha_n+n^3\alpha_{n-1}=S(n,n+2)-S(n,0)=0$ for $n\ge0$, with $\alpha_{-1}=0$; the boundary term vanishes because $B(n,n+1)=B(n,-1)=0$. Equivalently, $\mathcal L\Ap(y)=0$, where
\begin{equation}\label{eq:apery-operator}
 \mathcal L=\theta^3-y(2\theta+1)(17\theta^2+17\theta+5)+y^2(\theta+1)^3.
\end{equation}
In the following, $Q(y)\in y\Z[[y]]$ denotes the compositional inverse of the series $y(q)$ of \cref{thm:CZ}, so $Q(y(q))=q$. It has leading coefficient $1$: indeed, $y(q)\in q+q^2\Z[[q]]$, and the inverse is obtained recursively over $\Z$. Set $U(y)=Q(y)/y\in1+y\Z[[y]]$.

\begin{lemma}\label{lem:canonical-coordinate}
One has
\begin{equation}\label{eq:canonical-coordinate}
 \theta\log Q(y)=\frac{1}{\Ap(y)\sqrt{\Delta(y)}},
\end{equation}
where $\log Q(y)$ denotes $\log y+\log U(y)$ and the square root has constant term $1$.
\end{lemma}
\begin{proof}
By \cite[Lemma~2.3]{CZ}, the functions $y$ and $x$ can be expressed in terms of the common Hauptmodul $u=\eta_6^9\eta_1^3/(\eta_3^9\eta_2^3)$ as
$y=u(1-8u)/(1+u)$ and $x=u/((1+u)(1-8u))$. Substitution gives $(1-9x)^2y/x=\Delta(y)$. By \cref{thm:CZ,lem:dlog},
\[
 q\frac{d}{dq}\log y=(1-9x)Z
 =\Ap(y)(1-9x)\sqrt{y/x}=\Ap(y)\sqrt{\Delta(y)}.
\]
The constant terms determine the signs of the square roots. Inverting the change of variable gives \eqref{eq:canonical-coordinate}.
\end{proof}

For an indeterminate $E$, define $W_E(y)=\Ap(y)U(y)^E$, using the formal binomial expansion of $U(y)^E$ where $U(y)\in 1+y\Z[[y]]$, and put $w_n=w_n(E)=[y^n]W_E(y)$ for $n\ge0$. Thus $w_n(E)\in\Q[E]$, $w_n(0)=\alpha_n$, and $w_0(E)=1$. If $p$ is prime and $n<p$, the binomial expansion also gives $w_n(E)\in\Zp[E]$, since only the denominators $r!$ with $0\le r\le n$ occur. Write $\mathcal L_E$ for the operator obtained from \eqref{eq:apery-operator} by replacing each $\theta$ by $\theta+E$.

\begin{lemma}\label{lem:deformed-equation}
The following identity holds in $\Q[E][[y]]$:
\begin{equation}\label{eq:deformed-equation}
 \mathcal L_E W_E(y)=\frac{E^3 W_E(y)}{\Ap(y)^3\sqrt{\Delta(y)}}.
\end{equation}
\end{lemma}

\begin{proof}
By \eqref{eq:canonical-coordinate}, under the change of variable
$q=Q(y)$, we have
\[
 \D=\Ap\sqrt{\Delta}\,\theta.
\]
The modular factorization of the Ap\'ery differential operator
is a special case of
\cite[Proposition~1, equations~(1.11)--(1.13)]{GZGamma}.
For completeness, we verify directly that
\begin{equation}\label{eq:apery-operator-factorization}
 \mathcal L
 =\frac{1}{\Ap^2\sqrt{\Delta}}
  \circ\left(\D\right)^3
  \circ\frac{1}{\Ap},
\end{equation}
where functions are understood as multiplication operators.

Indeed, expanding \eqref{eq:apery-operator} gives
\[
 \mathcal L
 =\Delta\theta^3
  +\frac32(\theta\Delta)\theta^2
  +3y(y-9)\theta+y(y-5).
\]
Using $\mathcal L\Ap=0$, we compute
\begin{align*}
 &\theta\Bigl(
  2\Delta\Ap\theta^2\Ap
  -\Delta(\theta\Ap)^2
  +(\theta\Delta)\Ap\theta\Ap
  +y(y-10)\Ap^2
 \Bigr)\\
 =&2\Ap\Bigl(
  \Delta\theta^3\Ap
  +\frac32(\theta\Delta)\theta^2\Ap
  +3y(y-9)\theta\Ap
  +y(y-5)\Ap
 \Bigr)=2\Ap\mathcal L\Ap=0.
\end{align*}
Since the expression inside the derivative has constant term zero,
it follows that
\[
 2\Delta\Ap\theta^2\Ap
 -\Delta(\theta\Ap)^2
 +(\theta\Delta)\Ap\theta\Ap
 +y(y-10)\Ap^2=0.
\]
Rearranging this identity gives
\begin{equation}\label{eq:apery-second-order-identity}
 3\Delta\theta^2\Ap
 +3(\theta\Delta)\theta\Ap
 +3y(y-9)\Ap
 =\frac{\theta^2(\Delta\Ap^2)}{2\Ap}.
\end{equation}

Now, by the product rule and $\mathcal L\Ap=0$, we obtain
\begin{align*}
 \mathcal L\circ\Ap
 &=\Delta\Ap\theta^3
   +\left(
     3\Delta\theta\Ap
     +\frac32\Ap\theta\Delta
    \right)\theta^2+\left(
     3\Delta\theta^2\Ap
     +3(\theta\Delta)\theta\Ap
     +3y(y-9)\Ap
    \right)\theta\\
 &=\Delta\Ap\theta^3
   +3\sqrt{\Delta}\,
    \theta(\Ap\sqrt{\Delta})\theta^2
   +\frac{\theta^2(\Delta\Ap^2)}{2\Ap}\theta
 =\frac{1}{\Ap^2\sqrt{\Delta}}
   \left(\Ap\sqrt{\Delta}\,\theta\right)^3
 =\frac{1}{\Ap^2\sqrt{\Delta}}
   \left(\D\right)^3,
\end{align*}
where the second equality follows from
\eqref{eq:apery-second-order-identity}, and the third equality
follows by expanding the cube using the product rule.
This proves \eqref{eq:apery-operator-factorization}.

Then one apply this factorization to the deformed generating series.
Recall that $q=yU$ and $W_E=\Ap U^E$, so that
\[
 y^EW_E=\Ap q^E.
\]
Here $y^E$ is understood as a formal symbol satisfying
\[
 \theta(y^EF)=y^E(\theta+E)F.
\]
Consequently, by the definition of $\mathcal L_E$,
\[
 \mathcal L(y^EW_E)=y^E\mathcal L_EW_E.
\]
On the other hand, by \eqref{eq:apery-operator-factorization},
\begin{align*}
 y^E\mathcal L_EW_E
 &=\mathcal L(y^EW_E)=\mathcal L(\Ap q^E)\\
 &=\frac{1}{\Ap^2\sqrt{\Delta}}
   \left(\D\right)^3q^E=\frac{E^3q^E}{\Ap^2\sqrt{\Delta}}=\frac{E^3y^EW_E}{\Ap^3\sqrt{\Delta}}.
\end{align*}
Cancelling the formal factor $y^E$ proves
\eqref{eq:deformed-equation} in $\Q[E][[y]]$.
\end{proof}

\begin{lemma}\label{lem:shifted-recurrence-w}
Let $p>3$ be prime and $\eps\in p\Zp$.
Set $w_n=w_n(\eps)=[y^n]\Ap(y)U(y)^\eps$ for integers
$n\ge0$, and put $w_{-1}=0$.
Then $w_n\in\Zp$ for all $n\ge-1$, $w_0=1$,
and for $0\le n\le p-1$,
\begin{equation}\label{eq:shifted-recurrence-w}
 (n+1+\eps)^3w_{n+1}
 -R(n+\eps)w_n
 +(n+\eps)^3w_{n-1}
 \equiv0\pmod{p^3}.
\end{equation}
\end{lemma}

\begin{proof}
Since $U(y)\in1+y\Z[[y]]$ and
$\binom{\eps}{k}\in\Zp$ for all $k\ge0$,
the formal binomial expansion gives
$U(y)^\eps\in1+y\Zp[[y]]$.
Hence
\[
 W_\eps(y)=\Ap(y)U(y)^\eps
 =\sum_{n\ge0}w_ny^n\in1+y\Zp[[y]],
\]
which proves that $w_n\in\Zp$ and $w_0=1$. 
On the other hand, since $\Ap(y)\in1+y\Z[[y]]$ and
$\Delta(y)=1-34y+y^2$, we have
\[
 \Ap(y)^{-1},\ \Delta(y)^{-1/2}\in\Zp[[y]].
\]
Thus, by \cref{lem:deformed-equation} and
$E=\eps\in p\Zp$,
\[
 \mathcal L_\eps W_\eps(y)
 =\frac{\eps^3W_\eps(y)}
 {\Ap(y)^3\sqrt{\Delta(y)}}
 \in p^3\Zp[[y]].
\]
By the definition of $\mathcal L_\eps$, comparing
coefficients of $y^{n+1}$ gives
\begin{align*}
 [y^{n+1}]\mathcal L_\eps W_\eps(y)
 =(n+1+\eps)^3w_{n+1}
 -R(n+\eps)w_n
 +(n+\eps)^3w_{n-1}
 \equiv0\pmod{p^3},
\end{align*}
as desired.
\end{proof}

\begin{theorem}[Ap\'ery coefficients]\label{thm:shifted-apery}
Let $p>3$ be prime. For $\eps\in p\Zp$ and $0\le n\le p-1$,
\begin{equation}\label{eq:shifted-apery}
 P_p(n+\eps)\equiv [y^n]\Ap(y)U(y)^\eps\pmod{p^3}.
\end{equation}
\end{theorem}

\begin{proof}
Let $u_n=P_p(n+\eps)$ and
$w_n=[y^n]\Ap(y)U(y)^\eps$, with $w_{-1}=0$. 
By \cref{lem:shifted-recurrence,lem:shifted-recurrence-w},
\[
 u_0\equiv w_0=1\pmod{p^3},
\]
and subtracting \eqref{eq:shifted-recurrence-w}
from \eqref{eq:shifted-recurrence} gives
\begin{align*}
 (n+1+\eps)^3(u_{n+1}-w_{n+1})
 -R(n+\eps)(u_n-w_n)
 +(n+\eps)^3(u_{n-1}-w_{n-1})
 \equiv0\pmod{p^3}.
\end{align*}
For $n=0$, the last term vanishes modulo $p^3$,
since $\eps^3\in p^3\Zp$ and $u_{-1}\in\Zp$.
Moreover, $(n+1+\eps)^3\in\Zp^\times$
for $0\le n\le p-2$.
Induction therefore gives
\[
 u_n\equiv w_n\pmod{p^3},
 \qquad 0\le n\le p-1,
\]
which proves the theorem.
\end{proof}

\subsection{Extracting the Fourier coefficients of Hecke eigenforms}
Now we relate this deformation story to the Fourier coefficients of Hecke eigenforms. 
And finally, combining all results above, the main theorem will be proved. 

\begin{proposition}\label{prop:exact-coefficient}
For $d\in\mathcal D$ and a prime $p>3$,
\begin{equation}\label{eq:exact-coefficient}
 a_p(f_d)=[y^{n_d}]\Ap(y)U(y)^{-p/d}.
\end{equation}
\end{proposition}

\begin{proof}
For every $d\in\mathcal D$, from \cref{thm:diagonal-differentials} we note that
\begin{equation}\label{eq:branch-prime-coefficient}
 [q^p]\mathcal F_d=a_p(f_d).
\end{equation}

We next express the inverse of the local coordinate $t_d$ in terms
of $U$. Let $t$ be a formal variable and write $q(t)$ for the
compositional inverse of $t_d(q)$, so that $t_d(q(t))=t$ and
$q(t)=t+O(t^2)$. Recall that $Q(y)=yU(y)$ is the compositional
inverse of $y(q)$.

By \eqref{eq:td-def}, we have $t_d(q)^d=y(q^d)$.
Substituting $q(t)$ for $q$ and applying $Q$ gives
\[
 q(t)^d=Q(y(q(t)^d))=Q(t^d)=t^dU(t^d).
\]
Since $q(t)/t$ and $U(t^d)$ both have constant term $1$,
taking the formal $d$th root yields
\begin{equation}\label{eq:inverse-local-coordinate}
 q(t)=tU(t^d)^{1/d}.
\end{equation}
In particular,
\begin{equation}\label{eq:inverse-local-coordinate-power}
 q(t)^{-p}=t^{-p}U(t^d)^{-p/d},
\end{equation}
where the rational powers are defined by the formal binomial
expansion.

To study the coefficient of a power series, we shall use the formal residue identity
\begin{equation}\label{eq:coefficient-residue}
 [z^n]G(z)
 =\res_{z=0}\left(z^{-n}G(z)\frac{dz}{z}\right)
\end{equation}
for a formal power series $G(z)$. We also recall that the formal residue is invariant under
an invertible formal change of variable. More precisely,
for $H(q)\in\Q((q))$ and $q(t)=t+O(t^2)$,
\begin{equation}\label{eq:formal-residue-substitution}
 \res_{q=0}\bigl(H(q)\,dq\bigr)
 =
 \res_{t=0}\bigl(H(q(t))q'(t)\,dt\bigr).
\end{equation}

Set $J_d:=\{1,d\}$, the differential identities of
\cref{thm:diagonal-differentials} take the uniform form
\begin{equation}\label{eq:uniform-branch-differential}
 \mathcal F_d(q)\frac{dq}{q}
 =\Ap(t^d)\left(\sum_{j\in J_d}t^j\right)\frac{dt}{t},
 \qquad t=t_d(q).
\end{equation}

We now apply the residue calculation.
By \eqref{eq:branch-prime-coefficient} and
\eqref{eq:coefficient-residue},
\[
 a_p(f_d)
 =\res_{q=0}\left(
 q^{-p}\mathcal F_d(q)\frac{dq}{q}\right).
\]
Changing the variable from $q$ to $t$ by
\eqref{eq:formal-residue-substitution}, we obtain
\begin{align*}
 a_p(f_d)
 &=\res_{t=0}\left(
 q(t)^{-p}\mathcal F_d(q(t))
 \frac{q'(t)}{q(t)}\,dt\right).
\end{align*}
By \eqref{eq:uniform-branch-differential}, the differential
factor on the right-hand side is
\[
 \mathcal F_d(q(t))\frac{q'(t)}{q(t)}\,dt
 =\Ap(t^d)\left(\sum_{j\in J_d}t^j\right)\frac{dt}{t}.
\]
Substituting this identity together with
\eqref{eq:inverse-local-coordinate-power} gives
\begin{align*}
 a_p(f_d)
 &=\res_{t=0}\left(
 t^{-p}U(t^d)^{-p/d}\Ap(t^d)
 \left(\sum_{j\in J_d}t^j\right)\frac{dt}{t}
 \right)\\
 &=\sum_{j\in J_d}\res_{t=0}\left(
 t^{-(p-j)}\Ap(t^d)U(t^d)^{-p/d}\frac{dt}{t}
 \right)\\
 &=\sum_{j\in J_d}
 [t^{p-j}]\Ap(t^d)U(t^d)^{-p/d},
\end{align*}
where the last equality follows again from
\eqref{eq:coefficient-residue}.

It remains to determine which terms in the last sum
can contribute. Write
\[
 \Ap(y)U(y)^{-p/d}=\sum_{n\ge0}w_ny^n,
 \qquad
 w_n=[y^n]\Ap(y)U(y)^{-p/d}.
\]
Replacing $y$ by $t^d$, we have
\[
 \Ap(t^d)U(t^d)^{-p/d}
 =\sum_{n\ge0}w_nt^{dn}.
\]
In particular, this series is supported only in degrees
divisible by $d$. Consequently, for $j\in J_d$,
\[
 [t^{p-j}]\Ap(t^d)U(t^d)^{-p/d}
 =
 \begin{cases}
  w_{(p-j)/d},
       &p-j\in d\Z_{\ge0},\\
  0,   &\text{otherwise}.
 \end{cases}
\]

Since $d\in\{2,3,4,6\}$ and $p>3$ is prime, one has
$\gcd(p,d)=1$. It follows that the least positive residue $j_d$ of $p$
modulo $d$ belongs to $J_d$. Thus only the term indexed by $j_d$ contributes to the
residue calculation. Finally, using
$p-j_d=dn_d$, we obtain
\begin{align*}
 a_p(f_d)
 &= [t^{p-j_d}]\Ap(t^d)U(t^d)^{-p/d}\\
 &= [t^{dn_d}]\Ap(t^d)U(t^d)^{-p/d}
 = w_{n_d}= [y^{n_d}]\Ap(y)U(y)^{-p/d}.
\end{align*}
This proves \eqref{eq:exact-coefficient}.
\end{proof}

\begin{proof}[Proof of \cref{thm:LTYZ}]
Set $\eps=-p/d\in p\Zp$.
Since $0\le n_d\le p-1$, combining
\cref{prop:Hp-apery,thm:shifted-apery,prop:exact-coefficient}
gives
\[
 H_p(1/d)
 =P_p(n_d-p/d)
 \equiv w_{n_d}(-p/d)
 =a_p(f_d)\pmod{p^3}.
\]
This completes the proof.
\end{proof}

\appendix

\section{Modular-form computational certificates}\label{app:certificates}

We use the eta-quotient criterion and cusp-order formula \eqref{eq:eta-congruence}--\eqref{eq:cusp-order}. 
For $d=2,3,4,6$, write $\mathcal G_{d,j}$ for the $j$th eta quotient in the branch expression for $\mathcal G_d$ in \cref{thm:diagonal-differentials}, before its scalar coefficient $c_{d,j}$.  So
$\mathcal G_d=\sum_j c_{d,j}\mathcal G_{d,j}$. 
For each such eta quotient, the next table lists the two congruence sums, the positive square root of $\prod\delta^{r_\delta}$, and the minimum cusp order.  All weights are $4$; the congruence sums are divisible by $24$, we list the quotients, and by computation every minimum order is $1$. 
\[
\begin{array}{c|c|c|c|c|c}
\text{term} & N & \sum\delta r_\delta/24 & \sum(N/\delta)r_\delta/24
& \sqrt{\prod\delta^{r_\delta}} & \text{min. order}\\
\hline
\mathcal G_{2,1} & 24 & 1 & 3 & 64 & 1 \\
\mathcal G_{2,2} & 24 & 3 & 1 & 5184 & 1 \\
\hline
\mathcal G_{3,1} & 54 & 1 & 4 & 324 & 1 \\
\mathcal G_{3,2} & 54 & 4 & 1 & 26244 & 1 \\
\mathcal G_{3,3} & 54 & 2 & 5 & 324 & 1 \\
\mathcal G_{3,4} & 54 & 5 & 2 & 26244 & 1 \\
\hline
\mathcal G_{4,1} & 96 & 1 & 5 & 1024 & 1 \\
\mathcal G_{4,2} & 96 & 5 & 1 & 82944 & 1 \\
\mathcal G_{4,3} & 96 & 3 & 7 & 1024 & 1 \\
\mathcal G_{4,4} & 96 & 7 & 3 & 82944 & 1 \\
\hline
\mathcal G_{6,1} & 216 & 1 & 7 & 5184 & 1 \\
\mathcal G_{6,2} & 216 & 7 & 1 & 419904 & 1 \\
\mathcal G_{6,3} & 216 & 5 & 11 & 5184 & 1 \\
\mathcal G_{6,4} & 216 & 11 & 5 & 419904 & 1
\end{array}
\]

For completeness, the full cusp-order lists for the branch terms are as follows.
Here $c$ is the denominator. 

\paragraph{Level $24$.}
\[
\begin{array}{c|rrrrrrrr}
c & 1 & 2 & 3 & 4 & 6 & 8 & 12 & 24\\
\hline
\mathcal G_{2,1} & 3 & 3 & 1 & 3 & 1 & 3 & 1 & 1\\
\mathcal G_{2,2} & 1 & 1 & 3 & 1 & 3 & 1 & 3 & 3
\end{array}
\]

\paragraph{Level $54$.}
\[
\begin{array}{c|rrrrrrrr}
c & 1 & 2 & 3 & 6 & 9 & 18 & 27 & 54\\
\hline
\mathcal G_{3,1} & 4 & 5 & 4 & 5 & 2 & 1 & 2 & 1\\
\mathcal G_{3,2} & 1 & 2 & 1 & 2 & 5 & 4 & 5 & 4\\
\mathcal G_{3,3} & 5 & 4 & 5 & 4 & 1 & 2 & 1 & 2\\
\mathcal G_{3,4} & 2 & 1 & 2 & 1 & 4 & 5 & 4 & 5
\end{array}
\]

\paragraph{Level $96$.}
\[
\begin{array}{c|rrrrrrrrrrrr}
c & 1 & 2 & 3 & 4 & 6 & 8 & 12 & 16 & 24 & 32 & 48 & 96\\
\hline
\mathcal G_{4,1} & 5 & 5 & 3 & 5 & 3 & 7 & 3 & 7 & 1 & 7 & 1 & 1\\
\mathcal G_{4,2} & 1 & 1 & 7 & 1 & 7 & 3 & 7 & 3 & 5 & 3 & 5 & 5\\
\mathcal G_{4,3} & 7 & 7 & 1 & 7 & 1 & 5 & 1 & 5 & 3 & 5 & 3 & 3\\
\mathcal G_{4,4} & 3 & 3 & 5 & 3 & 5 & 1 & 5 & 1 & 7 & 1 & 7 & 7
\end{array}
\]

\paragraph{Level $216$.}
\begingroup
\setlength{\arraycolsep}{3pt}
\[
\begin{array}{c|rrrrrrrrrrrrrrrr}
c & 1 & 2 & 3 & 4 & 6 & 8 & 9 & 12 & 18 & 24 & 27 & 36 & 54 & 72 & 108 & 216\\
\hline
\mathcal G_{6,1} & 7 & 7 & 7 & 11 & 7 & 11 & 5 & 11 & 5 & 11 & 5 & 1 & 5 & 1 & 1 & 1\\
\mathcal G_{6,2} & 1 & 1 & 1 & 5 & 1 & 5 & 11 & 5 & 11 & 5 & 11 & 7 & 11 & 7 & 7 & 7\\
\mathcal G_{6,3} & 11 & 11 & 11 & 7 & 11 & 7 & 1 & 7 & 1 & 7 & 1 & 5 & 1 & 5 & 5 & 5\\
\mathcal G_{6,4} & 5 & 5 & 5 & 1 & 5 & 1 & 7 & 1 & 7 & 1 & 7 & 11 & 7 & 11 & 11 & 11
\end{array}
\]
\endgroup

The eta quotients occurring in the definitions of
$f_2$, $f_3$, $f_4$, and $f_6$ also satisfy the eta-quotient
criterion at levels $8$, $27$, $32$ and $216$, respectively.
Their two congruence sums are divisible by $24$,
their characters are trivial, and their minimum
cusp orders are all equal to $1$.
Hence $f_d\in S_4(\Gamma_0(N_d))$ for every $d\in\mathcal D$.

Sturm's theorem \cite{Sturm} says that equality through
$B=\lfloor k\cdot [\mathrm{SL}_2(\Z):\Gamma_0(N)]/12\rfloor$ proves equality of weight--$k$ modular forms on $\Gamma_0(N)$.  The exact computations used here are summarized by
\[
\begin{array}{l|c|c|c}
\text{comparison} & N & k & \text{Sturm bound}\\
\hline
\mathcal F_2=\mathcal G_2=f_2-9V_3f_2 & 24=8\cdot 3 & 4 & 16 \\
\mathcal F_3=\mathcal G_3=f_3+4V_2f_3 & 54=27\cdot 2 & 4 & 36 \\
\mathcal F_4=\mathcal G_4=f_4+9V_3f_4 & 96=32\cdot 3 & 4 & 64 \\
\mathcal F_6=\mathcal G_6=f_6         & 216=216\cdot 1 & 4 & 144
\end{array}
\]
For reproducibility, the newspace comparisons can be carried out in PARI/GP as follows. 

The computational verification consists of two steps.
First, we identify the eta expressions for $f_d$ with
normalized newforms at their respective levels $N_d$. 
For each $N_d$, we use \texttt{mfinit([N\_d,4],0)}
and \texttt{mfeigenbasis} in PARI/GP to compute the
normalized newforms, and compare their Fourier coefficients
with the eta expressions through the corresponding Sturm bound.
In each case, exactly one normalized newform matches.
Second, the identities $\mathcal G_d=\mathcal F_d$
are verified by comparing their Fourier coefficients
through the Sturm bounds at the levels $6d^2$.

\end{document}